\PassOptionsToPackage{expansion=false}{microtype}
\documentclass[12pt,a4paper]{amsart}
\usepackage[margin=25mm]{geometry}
\usepackage{mathpazo}
\usepackage{amsmath,amssymb,amsthm,graphicx,xcolor,tikz,microtype,hyperref}
\usetikzlibrary{positioning}
\definecolor{ink}{HTML}{173855}
\definecolor{accent}{HTML}{006D69}
\definecolor{maroon}{HTML}{800000}
\definecolor{navy}{HTML}{000080}
\hypersetup{colorlinks,linkcolor=accent,citecolor=accent,urlcolor=navy,pdftitle={Queue-number is not bounded by stack-number or by a polynomial in treewidth}}
\newcommand{\defn}[1]{\textcolor{maroon}{#1}}
\newcommand{\doi}[1]{\href{https://doi.org/#1}{doi:\,#1}}
\newtheorem{theorem}{Theorem}[section]
\newtheorem{lemma}[theorem]{Lemma}
\newtheorem{proposition}[theorem]{Proposition}
\newtheorem{corollary}[theorem]{Corollary}
\renewcommand{\paragraph}[1]{\par\medskip\noindent\textbf{#1}\ }
\newcommand{\qn}{\operatorname{qn}}
\newcommand{\sn}{\operatorname{sn}}
\newcommand{\tw}{\operatorname{tw}}
\title[Queue-number, stack-number and treewidth]{Queue-number is not bounded by stack-number\\ or by a polynomial in treewidth}
\author{Marcos Martín Salvador}
\address{Madrid, Spain}
\email{marcosmartinsalvador@gmail.com}
\author{David R. Wood}
\address{School of Mathematics, Monash University, Melbourne, Australia}
\email{david.wood@monash.edu}
\thanks{Research of Wood supported by the Australian Research Council and the Natural Sciences and Engineering Research Council of Canada.}

\begin{document}
\begin{abstract}
Stack- and queue-numbers are graph parameters that measure the respective powers of stack and queue data structures. 
Heath, Leighton and Rosenberg [\emph{SIAM J. Discrete Math.}, 1992] asked whether stack-number is bounded by queue-number, or vice versa. Dujmović, Eppstein, Hickingbotham, Morin and Wood [\emph{Combinatorica}, 2022] showed that 4-queue graphs have unbounded stack-number, implying stack-number is not bounded by queue-number. We show that 3-stack graphs have unbounded queue-number, implying queue-number is not bounded by stack-number. This completes the resolution of the problem of Heath, Leighton and Rosenberg. We deduce this theorem from a super-polynomial lower bound on queue-number as a function of treewidth, which answers a question of Dujmović, Morin and Wood [\emph{SIAM J. Comput.}, 2005].
\end{abstract}
\maketitle
\section{Introduction}\label{sec:intro}

Heath and Rosenberg~\cite{hr} and Heath, Leighton and Rosenberg~\cite{hlr} introduced queue layouts and stack layouts of graphs to measure the relative power of queues and stacks as data structures for processing graphs. Roughly speaking, the stack-number of a graph is the minimum number of stacks that can process its edges in some vertex order. The queue-number is the analogous quantity for queues. Precise definitions are given below. If a class of graphs had bounded queue-number and unbounded stack-number, then queues would be more powerful than stacks for this class. Conversely, if a class of graphs had bounded stack-number and unbounded queue-number, then stacks would be more powerful than queues for this class. This motivated Heath, Leighton and Rosenberg~\cite{hlr} to ask two questions. Is stack-number bounded by a function of queue-number? Is queue-number bounded by a function of stack-number?

Dujmović, Eppstein, Hickingbotham, Morin and Wood~\cite{dehmw} answered the first question in the negative, by constructing 4-queue graphs with unbounded stack-number. So there are graph classes for which queues are more powerful than stacks. The second question has remained open. We answer the second question in the negative by showing that bipartite 3-stack graphs have unbounded queue-number. Thus in the above sense, neither data structure is more powerful than the other.

\subsection*{Linear layouts}

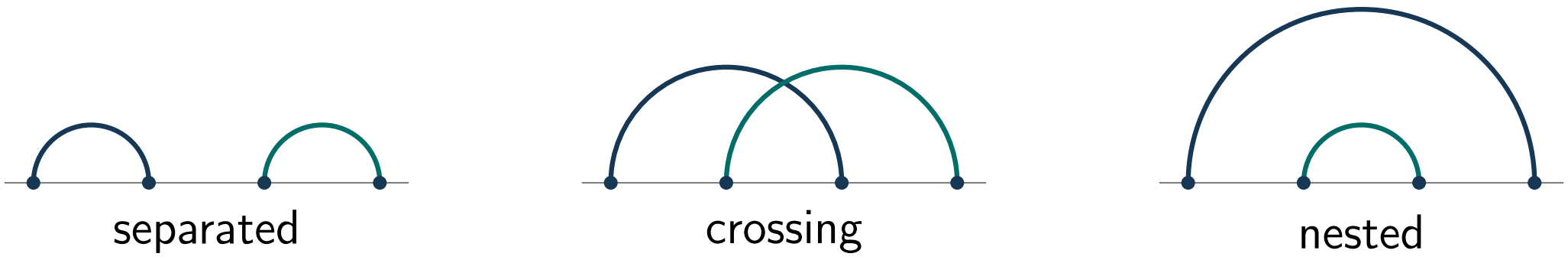
\begin{figure}[ht]
\centering
\begin{tikzpicture}[x=1cm,y=1cm]
\foreach \k/\a/\b/\c/\d/\name in {0/0/1/2/3/separated,5/0/2/1/3/crossing,10/0/3/1/2/nested}{
\begin{scope}[shift={(\k,0)}]
\draw[gray](-.25,0)--(3.25,0);
\draw[ink,very thick](\a,0) arc[start angle=180,end angle=0,radius={(\b-\a)/2}];
\draw[accent,very thick](\c,0) arc[start angle=180,end angle=0,radius={(\d-\c)/2}];
\foreach \x in {0,1,2,3}\fill[ink](\x,0)circle(1.7pt);
\node[font=\sffamily]at(1.5,-.42){\name};
\end{scope}}
\end{tikzpicture}
\caption{Separated edges can share a stack or a queue; crossing edges cannot share a stack; nested edges cannot share a queue.}
\label{fig:layouts}
\end{figure}

All graphs in this paper are finite and simple. Let $\prec$ be a linear order on the vertex set $V(G)$ of a graph $G$. Consider two edges $ab$ and $cd$ with four distinct ends, where $a\prec b$, $c\prec d$ and $a\prec c$. The edges $ab$ and $cd$ \defn{cross} if $a\prec c\prec b\prec d$. The edges $ab$ and $cd$ \defn{nest} if $a\prec c\prec d\prec b$. A \defn{stack} is a set of edges, no two of which cross. A \defn{queue} is a set of edges, no two of which nest. Figure~\ref{fig:layouts} illustrates these definitions.

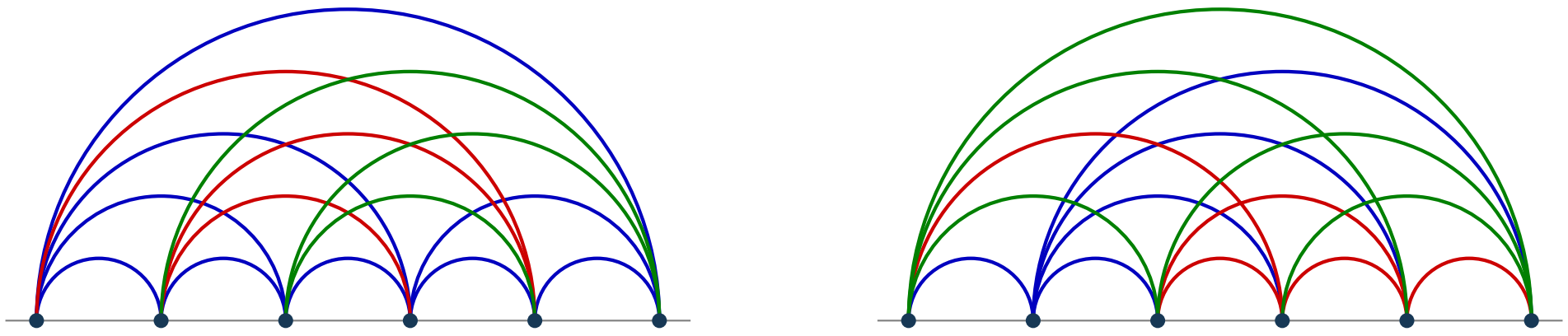
\begin{figure}[ht]
\centering
\begin{tikzpicture}[x=1cm,y=1cm]
\begin{scope}
\draw[gray](-.25,0)--(5.25,0);
\foreach \a/\b in {0/1,0/2,0/3,0/5,1/2,2/3,3/4,3/5,4/5}
 \draw[blue!75!black,thick](\a,0) arc[start angle=180,end angle=0,radius={(\b-\a)/2}];
\foreach \a/\b in {0/4,1/3,1/4}
 \draw[red!80!black,thick](\a,0) arc[start angle=180,end angle=0,radius={(\b-\a)/2}];
\foreach \a/\b in {1/5,2/4,2/5}
 \draw[green!50!black,thick](\a,0) arc[start angle=180,end angle=0,radius={(\b-\a)/2}];
\foreach \x in {0,...,5}\fill[ink](\x,0)circle(1.7pt);
\end{scope}
\begin{scope}[shift={(7,0)}]
\draw[gray](-.25,0)--(5.25,0);
\foreach \a/\b in {0/1,1/2,1/3,1/4,1/5}
 \draw[blue!75!black,thick](\a,0) arc[start angle=180,end angle=0,radius={(\b-\a)/2}];
\foreach \a/\b in {0/3,2/3,2/4,3/4,4/5}
 \draw[red!80!black,thick](\a,0) arc[start angle=180,end angle=0,radius={(\b-\a)/2}];
\foreach \a/\b in {0/2,0/4,0/5,2/5,3/5}
 \draw[green!50!black,thick](\a,0) arc[start angle=180,end angle=0,radius={(\b-\a)/2}];
\foreach \x in {0,...,5}\fill[ink](\x,0)circle(1.7pt);
\end{scope}
\end{tikzpicture}
\caption{A 3-stack layout (left) and a 3-queue layout (right) of $K_6$.}
\label{fig:k6}
\end{figure}

For an integer $k\geqslant 0$, a \defn{$k$-stack layout} of $G$ consists of a linear order of $V(G)$ and a partition of $E(G)$ into at most $k$ stacks with respect to this order. A \defn{$k$-queue layout} of $G$ consists of a linear order of $V(G)$ and a partition of $E(G)$ into at most $k$ queues with respect to this order. We say $G$ is a \defn{$k$-stack graph} or a \defn{$k$-queue graph} if it has the required layout. See Figure~\ref{fig:k6} for an example. 
The \defn{stack-number} $\sn(G)$ is the minimum integer $k$ such that $G$ has a $k$-stack layout. The \defn{queue-number} $\qn(G)$ is the minimum integer $k$ such that $G$ has a $k$-queue layout. 

Stack layouts are equivalent to book embeddings, which were introduced by Ollmann~\cite{oll}. Stack-number is also called \defn{book thickness} or \defn{page-number}. Heath and Rosenberg~\cite{hr} introduced queue layouts. The names come from the following process. Scan the vertex order from left to right. At each vertex, first remove all edges that end there, then insert all edges that start there. Of two edges with four distinct ends that are present at the same time, a stack removes the more recently inserted edge first, whereas a queue removes the earlier inserted edge first.

Heath, Leighton and Rosenberg~\cite{hlr} asked two questions. Does there exist a function $f\colon\mathbb N\to\mathbb N$ such that $\sn(G)\leqslant f(\qn(G))$ for every graph $G$? Does there exist a function $g\colon\mathbb N\to\mathbb N$ such that $\qn(G)\leqslant g(\sn(G))$ for every graph $G$? A negative answer to either question would require a graph class for which one parameter is bounded and the other parameter is unbounded. At the smallest nontrivial value, both questions have positive answers. Heath, Leighton and Rosenberg~\cite{hlr} proved that every 1-queue graph has a 2-stack layout, and that every 1-stack graph has a 2-queue layout.

\paragraph{Bounding stack-number by queue-number.}
The original paper of Heath, Leighton and Rosenberg~\cite{hlr} already exhibited a large gap between the two parameters. For the ternary Hamming graph on $n=3^d$ vertices, the queue-number is $O(\log n)$, whereas the stack-number is $\Omega(n^{1/9-\varepsilon})$ for each fixed $\varepsilon>0$. This rules out a polynomial function $f$. Dujmović, Eppstein, Hickingbotham, Morin and Wood~\cite{dehmw} ruled out every function $f$, by constructing a class of 4-queue graphs with unbounded stack-number. Hliněný and Straka~\cite{hs} and Straka~\cite{straka} gave shorter proofs of this result. Eppstein, Hickingbotham, Merker, Norin, Seweryn and Wood~\cite{three} subsequently constructed 4-queue graphs with bounded maximum degree  and unbounded stack-number. Finally, Leung~\cite{leung} constructed a class of 3-queue graphs with unbounded stack-number. 

\paragraph{Bounding queue-number by stack-number.}
The planar case was central to the second question. Yannakakis~\cite{yan} proved that every planar graph has a 4-stack layout. So a positive answer to the second question would imply that planar graphs have bounded queue-number, which was another major open problem asked by Heath, Leighton and Rosenberg~\cite{hlr} and answered by Dujmović, Joret, Micek, Morin, Ueckerdt and Wood~\cite{planar}, who proved that planar graphs have queue-number at most 49. This gives some evidence that queue-number might be bounded by stack-number. 

Dujmović and Wood~\cite{dw} showed that 3-stack graphs already capture the second question. More precisely, they proved that the following four statements are equivalent:
\begin{enumerate}
\item queue-number is bounded by a function of stack-number;
\item queue-number is bounded by a polynomial function of stack-number;
\item 3-stack graphs have bounded queue-number;
\item bipartite 3-stack graphs have bounded queue-number.
\end{enumerate}
The implications from (2) to (1), from (1) to (3) and from (3) to (4) are immediate. Dujmović and Wood~\cite[Theorem~8]{dw} proved that (4) implies (2).

Our first theorem shows that queue-number is not bounded by any function of stack-number. 

\begin{theorem}\label{thm:main}
For every integer $q\geqslant 0$, there is a bipartite graph $G$ such that
\[
 \operatorname{sn}(G)\leqslant 3 \qquad\text{and}\qquad \operatorname{qn}(G)>q.
\]
\end{theorem}

Three stacks are necessary in Theorem~\ref{thm:main}, since every 2-stack graph is planar~\cite{bk} and therefore has queue-number at most 49~\cite{planar}.

A \defn{mixed layout} of a graph consists of a linear order of its vertices and a partition of its edges into stacks and queues with respect to this order. The \defn{mixed number} of a graph is the minimum total number of stacks and queues in a mixed layout of the graph. Heath and Rosenberg~\cite{hr} introduced mixed layouts, and conjectured that every planar graph has a mixed 1-stack 1-queue layout. Pupyrev~\cite{pup} disproved this conjecture. Katheder, Kaufmann, Pupyrev and Ueckerdt~\cite[Theorem~4]{kkpu} proved that the following three statements are equivalent.
\begin{itemize}
\item Queue-number is bounded by a function of mixed number.
\item Queue-number is bounded by a function of stack-number.
\item Graphs that have a mixed 1-stack 1-queue layout have bounded queue-number.
\end{itemize}

Together with Theorem~\ref{thm:main}, this equivalence gives the following immediate corollary.

\begin{corollary}\label{cor:mixed}
For every integer $q\geqslant 0$, there is a graph $G$ with a mixed 1-stack 1-queue layout and $\qn(G)>q$.
\end{corollary}

\subsection*{Queue-number and treewidth}

To prove Theorem~\ref{thm:main}, we study the queue-number of graphs of bounded treewidth.

A \defn{tree-decomposition} of a graph $G$ consists of a tree $T$ and a set $X_t\subseteq V(G)$, called a \defn{bag}, for each node $t$ of $T$, such that the following two conditions hold. First, for every vertex $v$ of $G$, the nodes $t$ with $v\in X_t$ induce a nonempty connected subtree of $T$. Second, for every edge $vw$ of $G$, some bag contains both $v$ and $w$. The \defn{width} of the tree-decomposition is $\max_t|X_t|-1$. The \defn{treewidth} $\tw(G)$ is the minimum width of a tree-decomposition of $G$. Treewidth was introduced by Robertson and Seymour~\cite{rs}, and is now considered the standard measure of how tree-like a given graph is. See the textbook of Diestel~\cite{diestel} for background.

Graphs of small treewidth were among the first classes whose queue-number was studied. Every tree has a 1-queue layout, in which the vertices are ordered by breadth-first search~\cite{hr}. Outerplanar graphs, which have treewidth at most 2, have queue-number at most 2~\cite{hlr}. Rengarajan and Veni Madhavan~\cite{rv} proved that every graph with treewidth at most 2 has a 3-queue layout. Alam, Bekos, Gronemann, Kaufmann and Pupyrev~\cite{alam} proved that every planar 3-tree has queue-number at most 5.

Ganley and Heath~\cite{gh} proved that $\sn(G)\leqslant \tw(G)+1$ for every graph $G$, and asked whether queue-number is bounded by a function of treewidth. Let
\[
 Q(k)=\sup\{\qn(G):G\text{ is a graph with }\tw(G)\leqslant k\}.
\]

Dujmović, Morin and Wood~\cite{dmw} answered this question in the affirmative. They proved that every graph with treewidth $k$ has a track layout with a bounded number of tracks, and used the fact that a graph with a $t$-track layout has queue-number less than $t$~\cite{dpw}. The resulting upper bound on $Q(k)$ is doubly exponential in $k$. Dujmović, Morin and Wood~\cite{dmw} asked whether queue-number is bounded by a polynomial function of treewidth. This question was repeated by Dujmović, Joret, Micek, Morin, Ueckerdt and Wood~\cite{planar}. Wiechert~\cite{wiechert} improved the upper bound to single exponential and proved a linear lower bound. In particular, for every $k\geqslant 2$, 
\[
 k+1\leqslant Q(k)\leqslant 2^k-1.
\]
For $k=2$, the two bounds coincide, and so $Q(2)=3$, which answered a question of Rengarajan and Veni Madhavan~\cite{rv}.

The function $Q$ matters beyond graphs of bounded treewidth. Dujmović, Joret, Micek, Morin, Ueckerdt and Wood~\cite{planar} proved that every planar graph is a subgraph of the strong product of a graph of bounded treewidth, a path and a complete graph, and they deduced that planar graphs have bounded queue-number from a bound on the queue-number of graphs of bounded treewidth. The constant 49 comes from the bound of Alam et al.~\cite{alam} for planar 3-trees. For other classes with such a product structure, such as apex-minor-free graphs~\cite{planar} and $k$-planar graphs~\cite{dmwprod}, the general upper bound on $Q$ enters the resulting bound on queue-number. 

Our second main result shows that no polynomial upper bound exists.

\begin{theorem}\label{thm:tw}
For every integer $D\geqslant1$, there is a bipartite graph $G_D$ with
\[
 \tw(G_D)\leqslant 3D^4\qquad\text{and}\qquad\qn(G_D)\geqslant2^{D-2}.
\]
\end{theorem}

For $k\geqslant3$, let $D=\lfloor(k/3)^{1/4}\rfloor$. Then $D\geqslant1$ and $3D^4\leqslant k$. So Theorem~\ref{thm:tw} implies for every integer $k\geqslant3$,
\begin{equation}
\label{cor:superpoly}
 Q(k)\geqslant2^{\lfloor(k/3)^{1/4}\rfloor-2}.
\end{equation}

We also show that the graph $G_D$ in Theorem~\ref{thm:tw} has queue-number at most $2^D$ (Proposition~\ref{prop:upper}) and treewidth $\Theta(D^4)$ (Proposition~\ref{prop:width}). So $G_D$ cannot give a lower bound on $Q(k)$ better than $2^{O(k^{1/4})}$.

\subsection*{From treewidth to bipartite 3-stack graphs}\label{sec:threestack}

We now deduce Theorem~\ref{thm:main} from Theorem~\ref{thm:tw}. A \defn{subdivision} of a graph $G$ is a graph $G'$ obtained from $G$ by replacing each edge $vw$ by a path $P_{vw}$ from $v$ to $w$, where the internal vertices of the paths are new vertices, and distinct paths have no common internal vertex. The internal vertices of $P_{vw}$ are called the \defn{subdivision vertices} of the edge $vw$. We use several known results, starting with the following result of Dujmović and Wood~\cite[Lemma~27]{dw}.

\begin{lemma}[\cite{dw}]\label{lem:subdivision}
Let $t\geqslant1$ be an integer. If $G'$ is a subdivision of a graph $G$ with at most $t$ subdivision vertices on each edge, then
\[
 \qn(G)\leqslant\frac12\bigl(2\qn(G')+2\bigr)^{2t}-1.
\]
\end{lemma}

Ganley and Heath~\cite[Theorem~1]{gh} proved that graphs of bounded treewidth have bounded stack-number. 

\begin{theorem}[\cite{gh}]\label{thm:gh}
Every graph with treewidth at most $k$ has stack-number at most $k+1$.
\end{theorem}

Enomoto and Miyauchi~\cite{em} proved that every $n$-vertex graph has a 3-stack subdivision with $O(\log n)$ subdivision vertices on each edge. This result was refined by Dujmović and Wood~\cite[Theorem~7]{dw} as follows:

\begin{theorem}[\cite{dw}]\label{thm:dw}
Every graph $G$ with $\operatorname{sn}(G)\geqslant2$ has a 3-stack subdivision with $2\lceil\log_2\operatorname{sn}(G)\rceil-2$ subdivision vertices on each edge.
\end{theorem}

\begin{proof}[Proof of Theorem~\ref{thm:main}]
Choose an integer $D\geqslant 1$ sufficiently large so that $2^{D-2}>q$ and
\[
 2^{D-2}\geqslant (2q+2)^{8+16\log_2 D}.
\]
Let $G_D$ be the bipartite graph of Theorem~\ref{thm:tw}. Then $\qn(G_D)\geqslant 2^{D-2}>q$. If $\operatorname{sn}(G_D)\leqslant 3$, then we may simply take $G=G_D$.

Otherwise, $\operatorname{sn}(G_D)\geqslant 4$. By Theorem~\ref{thm:gh}, $\operatorname{sn}(G_D)\leqslant 3D^4+1\leqslant 4D^4$. By Theorem~\ref{thm:dw}, $G_D$ has a 3-stack subdivision $G'_D$ with the same even number $t$ of subdivision vertices on each edge, where
\[
 2\leqslant t = 2\lceil\log_2\operatorname{sn}(G_D)\rceil - 2 \leqslant 2\log_2(4D^4) = 4+8\log_2 D.
\]
Since $G_D$ is bipartite and each edge is replaced by a path of odd length, $G'_D$ is bipartite.

Suppose that $\qn(G'_D)\leqslant q$. By Theorem~\ref{thm:tw} and Lemma~\ref{lem:subdivision},
\[
 2^{D-2}\leqslant\qn(G_D)\leqslant\frac12(2q+2)^{2t}-1<(2q+2)^{8+16\log_2 D},
\]
contradicting our choice of $D$. Thus the bipartite graph $G=G'_D$ satisfies $\operatorname{sn}(G)\leqslant 3$ and $\qn(G)>q$.
\end{proof}

\subsection*{Outline}

Section~\ref{sec:construction} reduces queue layouts of bipartite graphs to monotone colourings, defines the graphs $G_D$, and bounds their treewidth. 
Section~\ref{sec:path} proves Theorem~\ref{thm:colours} and hence Theorem~\ref{thm:tw}. Section~\ref{sec:upper} shows that $\qn(G_D)\leqslant2^D$ and $\tw(G_D)=\Theta(D^4)$, so the method gives no more than Theorem~\ref{thm:tw}, and discusses an open problem. 

\section{Monotone colourings and the construction}\label{sec:construction}

Let $G$ be a bipartite graph with a fixed bipartition into a set $V_1$ of \defn{left vertices} and a set $V_2$ of \defn{right vertices}. We write each edge as a pair $(x,y)$ with $x\in V_1$ and $y\in V_2$. Let $<_{V_1}$ be a linear order on $V_1$, and let $<_{V_2}$ be a linear order on $V_2$. A \defn{monotone colouring} of $G$ with respect to $(<_{V_1},<_{V_2})$ is a function $\varphi$ from $E(G)$ to a set of colours with the following property. For all edges $(x,y)$ and $(x',y')$ with $\varphi(x,y)=\varphi(x',y')$ and $y<_{V_2}y'$, we have $x\leqslant_{V_1}x'$. We usually write $<$ for both orders.

In the terminology of Dujmović, Pór and Wood~\cite{dpw}, a monotone colouring with $k$ colours is a $(k,2)$-track layout of $G$ with tracks $(V_1,<_{V_1})$ and $(V_2,<_{V_2})$.

The following lemma is a reformulation of Pemmaraju's~\cite[Theorem~3.9]{pem} result that every $q$-queue bipartite graph has a separated $2q$-queue layout, preserving the order within each part. This idea has been repeatedly used in the literature~\cite{dmw,dpw,morin}.

\begin{lemma}[\cite{pem}]\label{lem:colouring}
Let $G$ be a bipartite graph with left vertices $V_1$ and right vertices $V_2$, and let $q\geqslant 0$ be an integer. If $G$ has a $q$-queue layout, then there are linear orders on $V_1$ and on $V_2$ and a monotone colouring of $G$ with respect to these orders with at most $2q$ colours.
\end{lemma}

\begin{proof}
Let $\prec$ be the vertex order of a $q$-queue layout of $G$. Order $V_1$ and $V_2$ by $\prec$. Colour each edge $(x,y)$ by its queue and by whether $x\prec y$ or $y\prec x$. If edges $(x,y)$ and $(x',y')$ of the same colour satisfy $y\prec y'$ and $x'\prec x$, then $x'\prec x\prec y\prec y'$ or $y\prec y'\prec x'\prec x$, and two edges in the same queue nest, which is a contradiction.
\end{proof}

\begin{figure}[ht]
\centering
\begin{tikzpicture}[x=1cm,y=1cm,every node/.style={font=\small}]
\tikzset{v/.style={circle,fill=ink,inner sep=1.4pt}}
\begin{scope}
\draw[gray](-.3,1.5)--(4.3,1.5)node[right,font=\footnotesize]{left vertices};\draw[gray](-.3,0)--(4.3,0)node[right,font=\footnotesize]{right vertices};
\node[v,label=above:$x$](x)at(1,1.5){};\node[v,label=above:$x'$](x2)at(3,1.5){};
\node[v,label=below:$y'$](y2)at(1,0){};\node[v,label=below:$y$](y)at(3,0){};
\draw[accent,very thick](x)--(y);\draw[accent,very thick](x2)--(y2);
\node[align=center]at(2,-1.35){(a) a pair of edges that\\no colour class contains};
\end{scope}
\begin{scope}[shift={(7,0)}]
\draw[gray](-.3,1.5)--(4.3,1.5);\draw[gray](-.3,0)--(4.3,0);
\node[v,label=above:$x$](x)at(2,1.5){};
\node[v,label=below:$y^-$](a)at(.3,0){};\node[v,label=below:$y$](m)at(2,0){};\node[v,label=below:$y^+$](c)at(3.7,0){};
\node[v,label=above:$x'$](o)at(3.6,1.5){};
\draw[accent,very thick](x)--(a)(x)--(c);
\draw[accent,very thick,dashed](o)--(m);
\node[align=center]at(2,-1.35){(b) an edge $(x',y)$ of colour $d$\\with $y^-<y<y^+$ has $x'=x$};
\end{scope}
\end{tikzpicture}
\caption{Monotone colourings. All edges drawn have the same colour.}
\label{fig:monotone}
\end{figure}
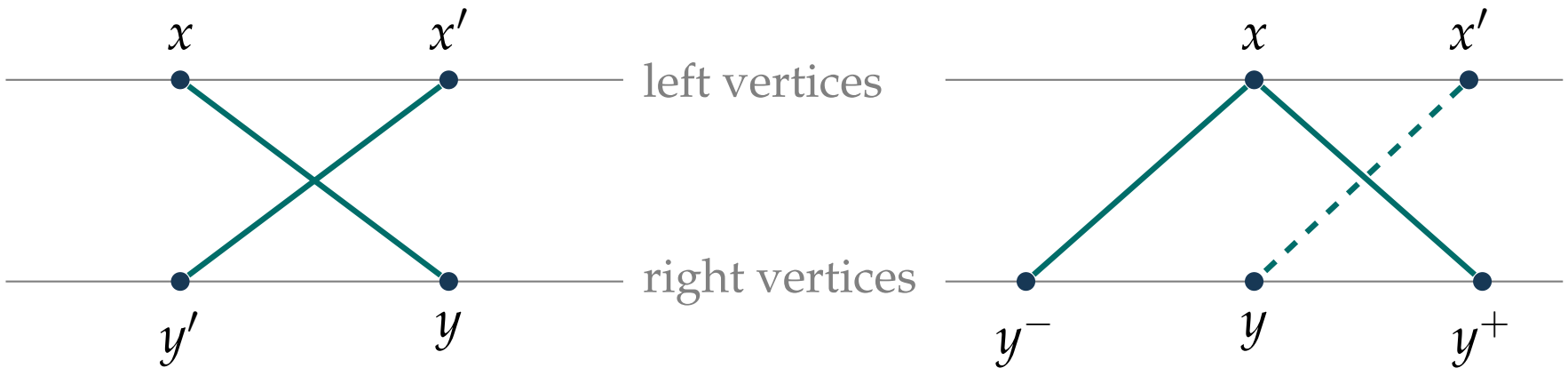

The next lemma, illustrated in 
Figure~\ref{fig:monotone}, follows directly from the definitions.

\begin{lemma}\label{lem:monotone}
Let $\varphi$ be a monotone colouring of a bipartite graph $G$ with respect to linear orders on its left vertices and on its right vertices.
\begin{enumerate}
\item[(a)] Let $z<z'$ be left vertices, and let $c$ be a colour. If $(z,y)$ and $(z',y')$ are edges of colour $c$, then $y\leqslant y'$.
\item[(b)] Let $x$ be a left vertex, let $d$ be a colour, and let $y^-<y^+$ be right vertices such that $(x,y^-)$ and $(x,y^+)$ are edges of colour $d$. Then every edge $(x',y)$ of colour $d$ with $y^-<y<y^+$ satisfies $x'=x$.
\end{enumerate}
\end{lemma}

By Lemma~\ref{lem:colouring}, the next theorem implies Theorem~\ref{thm:tw}.

\begin{theorem}\label{thm:colours}
For every integer $D\geqslant1$, there is a bipartite graph $G_D$, with a fixed bipartition into left vertices and right vertices, such that $\tw(G_D)\leqslant3D^4$ and, for all linear orders on the left vertices and on the right vertices of $G_D$, every monotone colouring of $G_D$ uses at least $2^{D-1}$ colours.
\end{theorem}

We now define the graph $G_D$ in Theorem~\ref{thm:colours}. Fix an integer $D\geqslant1$ for the rest of the paper. We use the following parameters.
\[
 L=2^D,\qquad N=3D^3,\qquad k_0=DN=3D^4,\qquad M=2k_0L^2 .
\]

\begin{figure}[ht]
\centering
\begin{tikzpicture}[x=1cm,y=1cm,every node/.style={font=\small}]
\tikzset{nd/.style={draw,rounded corners,inner sep=4pt,minimum height=6.5mm},
 v/.style={circle,fill=ink,inner sep=1.4pt}}
\node[nd](p)at(3.6,3.2){$A_p=\{x_1,x_2,x_3\}$};
\node[left=3pt of p]{$p$};
\node[nd,fill=accent!15](q1)at(0.9,0.6){$\{x_1,x_3,z_{q_1}\}$};
\node[nd,fill=accent!15](q2)at(3.6,0.6){$\{x_1,x_3,z_{q_2}\}$};
\node[nd,fill=accent!15](qM)at(7,0.6){$\{x_1,x_3,z_{q_M}\}$};
\node at(5.3,0.6){$\cdots$};
\node[below=2pt of q1]{$q_1$};\node[below=2pt of q2]{$q_2$};\node[below=2pt of qM]{$q_M$};
\draw(p)--(q1.north)(p)--(q2.north)(p)--(qM.north);
\draw[gray,dashed](p.south west)--(0.2,2.1)(p.south east)--(7.2,2.1);
\node[gray,font=\footnotesize,anchor=east]at(0.2,1.95){other kept sets};
\begin{scope}[shift={(10,0)}]
\foreach \i/\l in {0/x_1,1/x_2,2/x_3,3/z_{q_2}}{\node[v,label=above:$\l$](a\i)at(\i,2.6){};}
\node[v,label=below:$y_p$](yp)at(.7,.9){};
\node[v,label=below:$y_{q_2}$](yq)at(2.4,.9){};
\draw[gray](a0)--(yp)(a1)--(yp)(a2)--(yp);
\draw[accent,very thick](a0)--(yq)(a2)--(yq)(a3)--(yq);
\end{scope}
\end{tikzpicture}
\caption{A node $p$ of $T$ and the $M$ children of $p$ with kept set $\{x_1,x_3\}$ (left), and the neighbours of $y_p$ and $y_{q_2}$ in $G_D$ (right).}
\label{fig:construction}
\end{figure}
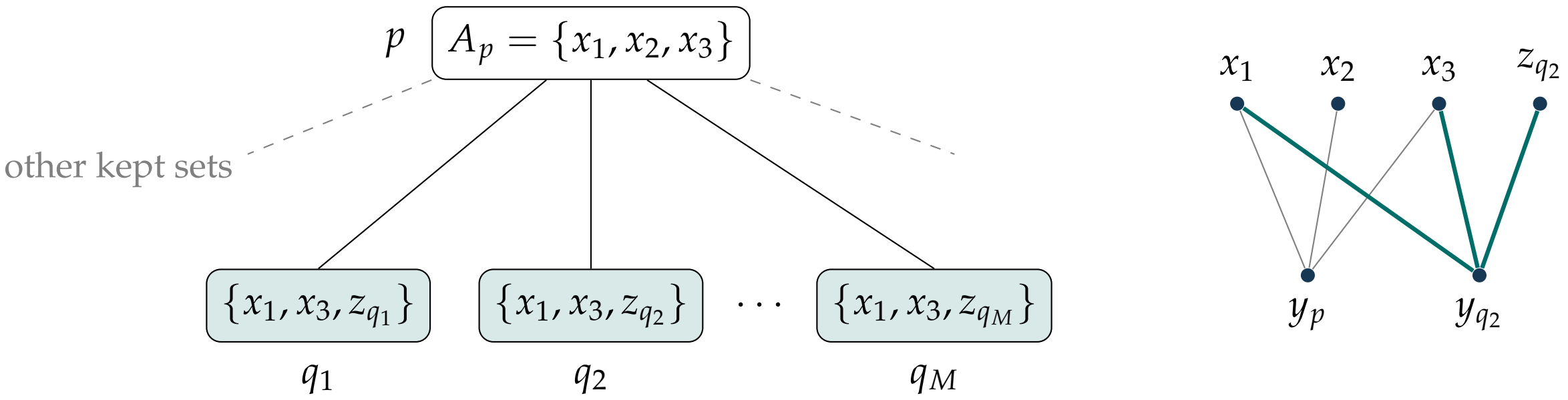

We first define a rooted tree $T$. The \defn{depth} of a node is the distance from the root to the node in $T$. Each node $p$ of $T$ has a set $A_p$ of left vertices in $G_D$, called the \defn{active set} of $p$. The nodes and their active sets are defined recursively as follows.
\begin{itemize}
\item The root $r$ of $T$ has depth 0, and $A_r=\emptyset$.
\item Let $p$ be a node of depth less than $L$. For each set $K\subseteq A_p$ with $|K|\leqslant k_0-1$ and for each integer $i\in\{1,\dots,M\}$, the node $p$ has one child $q=(p,K,i)$. The set $K$ is the \defn{kept set} of $q$. A new left vertex $z_q$ is created, and
\[
 A_q=K\cup\{z_q\}.
\]
\item Every node of depth $L$ is a leaf of $T$.
\end{itemize}
Each active set has at most $k_0$ elements, since $|A_q|=|K|+1$. Let $P$ be the set of nodes of $T$ other than the root. The graph $G_D$ is the bipartite graph with left vertices $V_1$, right vertices $V_2$ and edge set $E$, where
\[
 V_1=\{z_p:p\in P\},\qquad V_2=\{y_p:p\in P\},\qquad E=\{(x,y_p):p\in P,\ x\in A_p\}.
\]
So each node $p\in P$ contributes one left vertex $z_p$ and one right vertex $y_p$, and the neighbours of $y_p$ are exactly the vertices in the active set $A_p$. Figure~\ref{fig:construction} illustrates the construction.

We use the following property of the construction repeatedly. A node $q$ is \defn{below} a node $p$ if $p$ lies on the path of $T$ from the root to $q$. In particular, every node is below itself. If $z_p$ belongs to $A_q$, then $q$ is below $p$, and $z_p$ belongs to the active set of every node on the path from $p$ to $q$.

\begin{lemma}\label{lem:width}
The graph $G_D$ has treewidth at most $k_0=3D^4$.
\end{lemma}

\begin{proof}
We use the tree $T$. The bag of each node $p\in P$ is $A_p\cup\{y_p\}$, and the bag of the root is empty. Every edge $(x,y_p)$ of $G_D$ lies in the bag of $p$. Each right vertex lies in exactly one bag. For each $p\in P$, the nodes whose bags contain $z_p$ induce a connected subtree of $T$ that contains $p$. Hence this is a tree-decomposition of $G_D$. Every bag has at most $k_0+1$ elements.
\end{proof}

\section{Proof of the lower bound}\label{sec:path}

This section proves Theorem~\ref{thm:colours}. Here is the basic idea. 
Given a monotone colouring of $G_D$ with $C$ colours, we choose a path $p_1,\dots,p_L$ down the tree $T$, where $p_1$ is a child of the root. The colouring defines certain subsets of $\{1,\dots,L\}$, called histories, each with at most $C$ elements. Some history contains every $s$ such that $z_{p_s}$ is in the active set of $p_L$. We choose the path while maintaining samples of earlier steps. Every entry $s$ of the final sample satisfies $z_{p_s}\in A_{p_L}$. A probabilistic argument at each merge ensures that, simultaneously for every history $H$, the proportion of entries of the final sample in $H$ is at most $|H|/L+\frac12$. Since some history $H$ contains the whole sample, $|H|\geqslant L/2$. Hence $C\geqslant|H|\geqslant L/2=2^{D-1}$.

For the rest of the proof of Theorem~\ref{thm:colours}, fix linear orders on the left vertices and on the right vertices of $G_D$, and fix a monotone colouring $\varphi$ of $G_D$ with respect to these orders. Let $C$ be the number of colours used by $\varphi$. Fix an arbitrary linear order of the colours. Suppose, for a contradiction, that $C<L/2=2^{D-1}$.

We begin with intervals of right vertices associated with a node. A colour $c$ \defn{occurs} at a left vertex $x$ if some edge incident with $x$ has colour $c$. Let $p\in P$, and let $c$ be a colour that occurs at $z_p$. The \defn{interval} $I(p,c)$ is the set of right vertices $y$ with $y_1\leqslant y\leqslant y_2$, where $y_1$ and $y_2$ are the first and last right vertices joined to $z_p$ by edges of colour $c$ (possibly the same vertex).

\begin{lemma}\label{lem:intervalorder}
Let $p$ and $p'$ be distinct children of one node with $z_p<z_{p'}$, and let $c$ be a colour that occurs at both $z_p$ and $z_{p'}$. Then every right vertex of $I(p,c)$ precedes every right vertex of $I(p',c)$.
\end{lemma}

\begin{proof}
Let $y_2$ be the last right vertex of $I(p,c)$, and let $y'_1$ be the first right vertex of $I(p',c)$. By Lemma~\ref{lem:monotone}(a), $y_2\leqslant y'_1$. Every neighbour of $z_p$ is of the form $y_q$ with $q$ below $p$, and similarly for $z_{p'}$. Since no node is below both $p$ and $p'$, $y_2\neq y'_1$.
\end{proof}

\begin{figure}[ht]
\centering
\begin{tikzpicture}[x=1cm,y=1cm,every node/.style={font=\small}]
\tikzset{v/.style={circle,fill=ink,inner sep=1.4pt}}
\draw[gray](-.3,0)--(12.3,0)node[right,font=\footnotesize]{right vertices};
\foreach \a/\b/\l in {0/2.2/p^-,4.4/7.4/p,9.6/11.8/p^+}{
 \draw[ink,thick](\a,-.25)--(\a,-.4)--(\b,-.4)--(\b,-.25);
 \node at({(\a+\b)/2},-.75){$I(\l,c)$};}
\node at(3.3,-.75){$\cdots$};\node at(8.5,-.75){$\cdots$};
\node[v,label=above:{$x=z_u$}](x)at(6,2){};
\node[v,label={[label distance=1pt]135:$y^-$}](a)at(1.4,0){};
\node[v,label={[label distance=1pt]45:$y^+$}](c)at(10.4,0){};
\draw[accent,very thick](x)--(a)(x)--(c);
\draw[accent,thick](-.3,-1.35)--(-.3,-1.5)--(12.3,-1.5)--(12.3,-1.35);
\node at(5.9,-1.85){$I(u,d)$};
\end{tikzpicture}
\caption{A good node $p$ that records a triple $(c,x,d)$. }
\label{fig:good}
\end{figure}
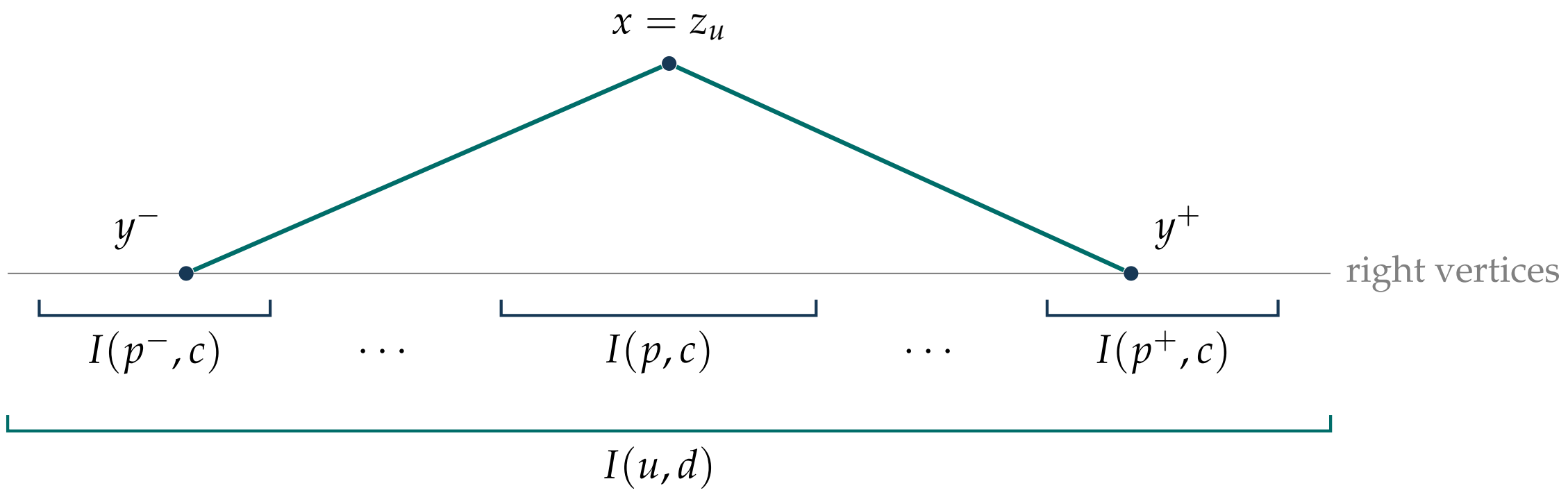

Next we describe which children may be chosen. Let $p\in P$ be a node with kept set $K$. As illustrated in Figure~\ref{fig:good}, the node $p$ \defn{records} a triple $(c,x,d)$ if $c$ is a colour that occurs at $z_p$, and $x$ is a left vertex in $K$ that is joined to some right vertex in $I(p,c)$ by an edge of colour $d$. Consider the $M$ children of the parent of $p$ that have kept set $K$, and order these children $q$ by the vertices $z_q$. The node $p$ is \defn{good} if, for every triple recorded by $p$, both an earlier child and a later child among these $M$ children record the same triple.

\begin{lemma}\label{lem:goodexists}
Let $p$ be a node of $T$ of depth less than $L$, and let $K\subseteq A_p$ with $|K|\leqslant k_0-1$. Then some child of $p$ with kept set $K$ is good.
\end{lemma}

\begin{proof}
Each triple recorded by a child of $p$ with kept set $K$ consists of two colours and an element of $K$. So there are at most $k_0C^2$ such triples. For each triple, at most two children are the first or the last to record this triple. So at most $2k_0C^2<2k_0L^2=M$ of the $M$ children with kept set $K$ are not good.
\end{proof}

\begin{lemma}\label{lem:good}
Let $p\in P$ be a good node that records a triple $(c,x,d)$, and let $u$ be the node with $x=z_u$. Then the following hold.
\begin{enumerate}
\item[(a)] Every edge of colour $d$ whose right vertex lies in $I(p,c)$ has left vertex $x$.
\item[(b)] $I(p,c)\subseteq I(u,d)$.
\end{enumerate}
\end{lemma}

\begin{proof}
Since $p$ is good, there are children $p^-$ and $p^+$ of the parent of $p$ with $z_{p^-}<z_p<z_{p^+}$ that both record $(c,x,d)$. So some right vertex $y^-\in I(p^-,c)$ and some right vertex $y^+\in I(p^+,c)$ are joined to $x$ by edges of colour $d$. By Lemma~\ref{lem:intervalorder}, $y^-<y<y^+$ for every right vertex $y\in I(p,c)$. Now (a) follows from Lemma~\ref{lem:monotone}(b), applied to the edges $(x,y^-)$ and $(x,y^+)$. By definition, $I(u,d)$ contains $y^-$, $y^+$ and all right vertices between them, which gives (b).
\end{proof}

Fix a path $p_0,p_1,\dots,p_L$ in $T$ from the root to a leaf, such that the nodes $p_1,\dots,p_L$ are good. We refer to the integers $1,\dots,L$ as \defn{steps}. For each step $t$, let $K_t$ be the kept set of $p_t$, and write $z_t$ for $z_{p_t}$ and $I_t(c)$ for $I(p_t,c)$. So $K_t\subseteq A_{p_{t-1}}$ and $A_{p_t}=K_t\cup\{z_t\}$.

We consider pairs $(t,c)$, where $t$ is a step and $c$ is a colour that occurs at $z_t$. Some of these pairs have a \defn{predecessor}, which is another such pair $(s,d)$ with $s<t$, defined as follows. If no left vertex in $K_t$ has a neighbour in $I_t(c)$, then $(t,c)$ has no predecessor. Otherwise, let $s$ be the maximum integer such that $z_s\in K_t$ and $z_s$ has a neighbour in $I_t(c)$. Let $d$ be the smallest colour of an edge that joins $z_s$ to a right vertex in $I_t(c)$. Then $(s,d)$ is the predecessor of $(t,c)$. Here $s<t$, since $z_s\in K_t$. Moreover, $p_t$ records the triple $(c,z_s,d)$, and so Lemma~\ref{lem:good} applies to this triple.

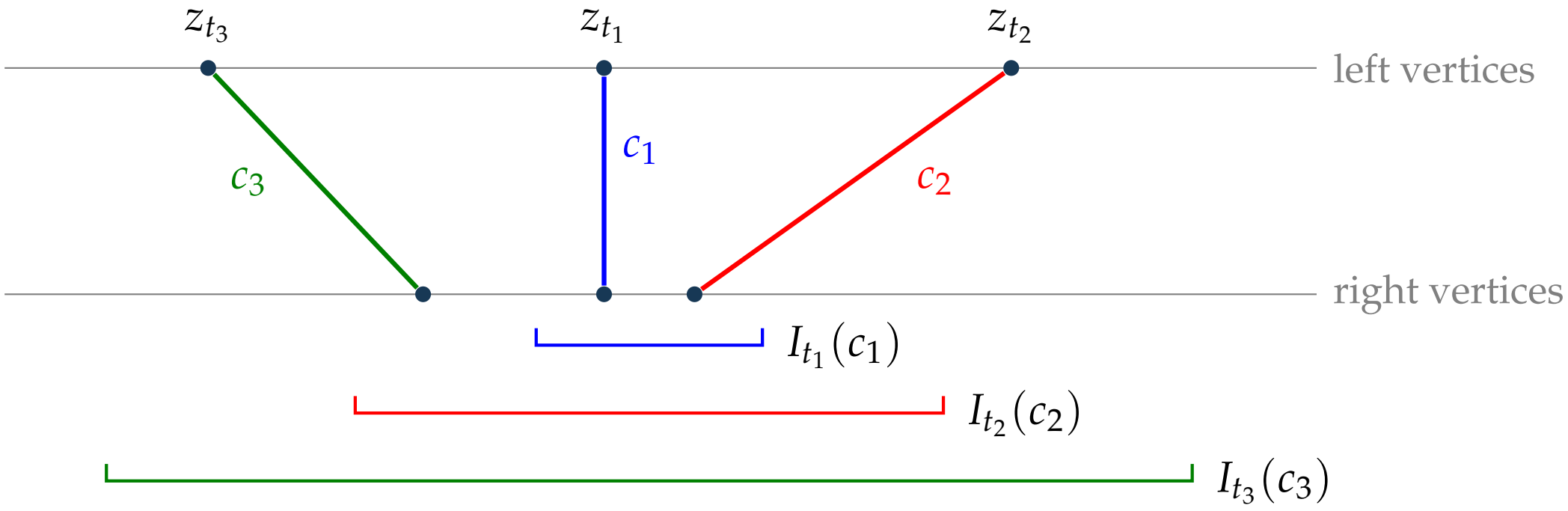
\begin{figure}[ht]
\centering
\begin{tikzpicture}[x=1cm,y=1cm,every node/.style={font=\small}]
\tikzset{v/.style={circle,fill=ink,inner sep=1.4pt}}
\draw[gray](-.3,0)--(11.3,0)node[right,font=\footnotesize]{right vertices};
\draw[gray](-.3,2)--(11.3,2)node[right,font=\footnotesize]{left vertices};
\node[v,label=above:$z_{t_3}$](z3)at(1.5,2){};
\node[v,label=above:$z_{t_2}$](z2)at(8.6,2){};
\node[v,label=above:$z_{t_1}$](z1)at(5,2){};
\node[v](a)at(5,0){};\node[v](b)at(5.8,0){};\node[v](c)at(3.4,0){};
\draw[blue,very thick](z1)--node[right,pos=.35]{$c_1$}(a);
\draw[red,very thick](z2)--node[below right,pos=.35]{$c_2$}(b);
\draw[green!50!black,very thick](z3)--node[below left,pos=.35]{$c_3$}(c);
\foreach \a/\b/\y/\l/\col in {4.4/6.4/-.45/1/blue,2.8/8/-1.05/2/red,.6/10.2/-1.65/3/green!50!black}{
 \draw[\col,thick](\a,\y+.15)--(\a,\y)--(\b,\y)--(\b,\y+.15);
 \node[anchor=west]at(\b+.05,\y){$I_{t_\l}(c_\l)$};}
\end{tikzpicture}
\caption{A history $\{t_1,t_2,t_3\}$. For $i\in\{2,3\}$, the vertex $z_{t_i}$ has an edge of colour $c_i$ to a right vertex in $I_{t_{i-1}}(c_{i-1})$.}
\label{fig:history}
\end{figure}

Given a pair $(t_1,c_1)$, let $(t_{i+1},c_{i+1})$ be the predecessor of $(t_i,c_i)$ for $i\geqslant1$, until some pair $(t_m,c_m)$ has no predecessor. As illustrated in 
Figure~\ref{fig:history}, the \defn{history} of $(t_1,c_1)$ is the set $\{t_1,\dots,t_m\}$. Here $t_1>t_2>\dots>t_m$. By Lemma~\ref{lem:good}(b),
\begin{equation}\label{eq:nested}
 I_{t_1}(c_1)\subseteq I_{t_2}(c_2)\subseteq\dots\subseteq I_{t_m}(c_m).
\end{equation}

\begin{lemma}\label{lem:short}
Every history has at most $C$ elements.
\end{lemma}

\begin{proof}
Let $\{t_1,\dots,t_m\}$ be the history of $(t_1,c_1)$, with the notation above. We show that the colours $c_1,\dots,c_m$ are pairwise distinct. Let $1\leqslant i<j\leqslant m$. The left vertex $z_{t_i}$ is joined by an edge $e$ of colour $c_i$ to a right vertex in $I_{t_i}(c_i)$, and $I_{t_i}(c_i)\subseteq I_{t_{j-1}}(c_{j-1})$ by~\eqref{eq:nested}. The node $p_{t_{j-1}}$ is good and records the triple $(c_{j-1},z_{t_j},c_j)$. By Lemma~\ref{lem:good}(a), every edge of colour $c_j$ whose right vertex lies in $I_{t_{j-1}}(c_{j-1})$ has left vertex $z_{t_j}$. Since $z_{t_i}\neq z_{t_j}$, the colour of $e$ is not $c_j$. So $c_i\neq c_j$.
\end{proof}

For $t\in\{1,\dots,L\}$, let $\mathcal H_t$ be the family that consists of the empty set and the histories of all pairs $(s,c)$ with $s\leqslant t$. So $|\mathcal H_t|\leqslant1+tC$. Since the predecessor of $(s,c)$ depends only on $c$ and $p_1,\dots,p_s$, the family $\mathcal H_t$ is determined by $p_1,\dots,p_t$.

\begin{lemma}\label{lem:early}
If $H$ is a history and $t$ is a step, then $H\cap\{1,\dots,t\}\in\mathcal H_t$.
\end{lemma}

\begin{proof}
Let $H=\{t_1,\dots,t_m\}$ be the history of $(t_1,c_1)$, with the notation above. If $t_i>t$ for every $i$, then $H\cap\{1,\dots,t\}=\emptyset\in\mathcal H_t$. Otherwise, let $i$ be minimum such that $t_i\leqslant t$. Then $H\cap\{1,\dots,t\}=\{t_i,\dots,t_m\}$, which is the history of $(t_i,c_i)$.
\end{proof}

\begin{lemma}\label{lem:contains}
Some history contains every step $s$ with $z_s\in A_{p_L}$.
\end{lemma}

\begin{proof}
Let $y$ be the right vertex $y_{p_L}$, let $c=\varphi(z_L,y)$, and let $H$ be the history of $(L,c)$. Then $y\in I_L(c)$. By~\eqref{eq:nested}, $y$ lies in the interval $I_t(c')$ of every pair $(t,c')$ that is reached from $(L,c)$ by repeatedly taking predecessors.

Suppose, for a contradiction, that $z_s\in A_{p_L}$ and $s\notin H$ for some step $s$. Since $L\in H$, we have $s<L$. Let $t$ be the smallest element of $H$ that is larger than $s$, and let $(t,c')$ be the corresponding pair. Since $z_s\in A_{p_L}$, the left vertex $z_s$ belongs to the active set of every node $p_s,\dots,p_L$, and so $z_s\in K_t$. Moreover, $z_s$ is adjacent to $y$, which lies in $I_t(c')$. So $(t,c')$ has a predecessor $(s',d)$, where $s\leqslant s'<t$ by the maximality in the definition of predecessor. Then $s'\in H$, and $s'\neq s$ since $s\notin H$. So $s<s'<t$, which contradicts the choice of $t$.
\end{proof}

\begin{figure}[ht]
\centering
\begin{tikzpicture}[x=7mm,y=7mm,font=\small]
\tikzset{dark/.style={fill=accent!60},pale/.style={fill=white}}
\foreach \i/\s in {0/dark,1/pale,2/dark,3/dark,4/pale,5/dark,6/pale,7/dark} \draw[\s] (\i,2.4) rectangle ++(0.8,0.7);
\foreach \i/\s in {0/pale,1/pale,2/dark,3/pale,4/dark,5/pale,6/pale,7/dark} \draw[\s] (\i,1.2) rectangle ++(0.8,0.7);
\foreach \i/\s in {0/dark,1/pale,2/dark,3/pale,4/dark,5/dark,6/pale,7/dark} \draw[\s] (\i,-0.4) rectangle ++(0.8,0.7);
\foreach \i in {0,2,5,6} \draw[ink,ultra thick] (\i-0.06,2.34) rectangle ++(0.92,0.82);
\foreach \i in {1,3,4,7} \draw[ink,ultra thick] (\i-0.06,1.14) rectangle ++(0.92,0.82);
\node[anchor=east] at (-0.3,2.75) {sample of $J$};
\node[anchor=east] at (-0.3,1.55) {sample of $J'$};
\node[anchor=east] at (-0.3,-0.05) {sample of $J\cup J'$};
\node[anchor=west] at (8.1,2.75) {density $5/8$};
\node[anchor=west] at (8.1,1.55) {density $3/8$};
\node[anchor=west] at (8.1,-0.05) {density $5/8$};
\end{tikzpicture}
\caption{A merge with eight entries per sample.}
\label{fig:merge}
\end{figure}
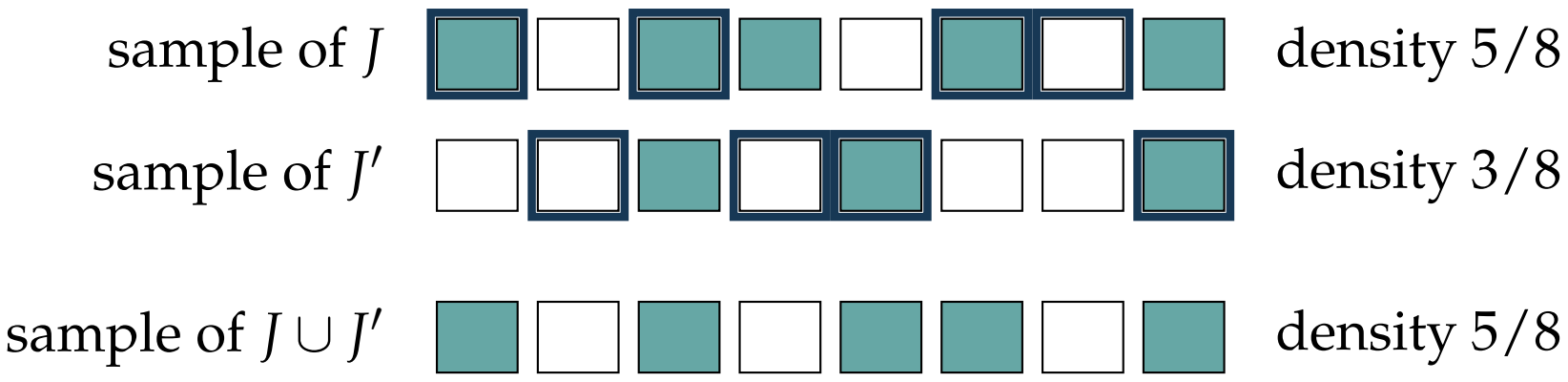

We now choose the path $p_0,p_1,\dots,p_L$. A \defn{sample} of a set $J$ of steps is a list of $N$ elements of $J$, in which repetitions are allowed. During the construction of the path, we maintain a list of samples, which is initially empty. We store each sample together with the set $J$ of steps from which it was drawn. After $p_t$ is chosen at step $t$, we update the list as follows. First, append the sample of $\{t\}$ that consists of $N$ copies of $t$. Then, while the last two samples in the list are samples of sets $J$ and $J'$ of equal size, \defn{merge} these two samples. That is, replace them by one sample of $J\cup J'$, such that for each $i\in\{1,\dots,N\}$, entry $i$ of the new sample is entry $i$ of one of the two old samples. Lemma~\ref{lem:merge} below guarantees a suitable simultaneous choice for all positions. Figure~\ref{fig:merge} shows an example. After step $t$ and the subsequent merges, the list consists of samples of sets of consecutive steps that partition $\{1,\dots,t\}$, and the sizes of these sets are the distinct powers of 2 that sum to $t$. For example, after step 7 there are samples of $\{1,2,3,4\}$, $\{5,6\}$ and $\{7\}$. After step 8, three merges leave one sample of $\{1,\dots,8\}$.

Let $K_1=\emptyset$. For $t\in\{1,\dots,L-1\}$, let $K_{t+1}$ be the set of left vertices $z_s$ such that $s$ occurs in some sample in the list after step $t$ and the subsequent merges. At each step $t\in\{1,\dots,L\}$, let $p_t$ be a good child of $p_{t-1}$ with kept set $K_t$. Such a child exists by Lemma~\ref{lem:goodexists} and the next lemma.

\begin{lemma}\label{lem:kept}
For every $t\in\{1,\dots,L\}$, if $s$ occurs in some sample in the list after step $t$ and the subsequent merges, then $z_s\in A_{p_t}$. If $t<L$, then $K_{t+1}\subseteq A_{p_t}$ and $|K_{t+1}|\leqslant k_0-1$.
\end{lemma}

\begin{proof}
Every entry $s$ of a sample after step $t$ is equal to $t$ or occurs in a sample before step $t$, and so $z_s\in K_t\cup\{z_t\}=A_{p_t}$. In particular, $K_{t+1}\subseteq A_{p_t}$ if $t<L$.

Now let $t<L=2^D$. After step $t$ and the subsequent merges, the list consists of samples of sets of distinct sizes in $\{1,2,4,\dots,2^{D-1}\}$. A sample of a set of size 1 has one distinct entry, and each of the at most $D-1$ other samples has at most $N$ distinct entries. Since $N\geqslant3$,
\[
 |K_{t+1}|\leqslant(D-1)N+1\leqslant DN-1=k_0-1 .\qedhere
\]
\end{proof}

The \defn{density} of a set $H$ of steps in a sample is the number of positions $i\in\{1,\dots,N\}$ such that entry $i$ of the sample belongs to $H$, divided by $N$.

\begin{lemma}\label{lem:merge}
Every merge that is carried out after step $t$ can be done such that, for every $H\in\mathcal H_t$, the density of $H$ in the new sample is at most the average of the densities of $H$ in the two old samples plus $\frac{1}{2D}$.
\end{lemma}

\begin{proof}
Fix the path prefix $p_0,\dots,p_t$ and the two samples to be merged. Choose each entry of the new sample independently and uniformly at random from the two corresponding old entries. The family $\mathcal H_t$ does not depend on these choices, since $\mathcal H_t$ is determined by $p_1,\dots,p_t$. Fix $H\in\mathcal H_t$. Let $n$ be the number of positions at which exactly one of the two old entries belongs to $H$. Then the density of $H$ in the new sample minus the average of the densities of $H$ in the two old samples equals $S/(2N)$, where $S$ is the sum of $n$ independent random variables, each uniformly distributed on $\{-1,1\}$. If $n=0$, then $S=0$ and the density is unchanged from the average. Otherwise, since $n\leqslant N=3D^3$, Hoeffding's inequality~\cite{hoeff} gives
\[
 \mathbb{P}\Bigl(\frac{S}{2N}>\frac{1}{2D}\Bigr)=\mathbb{P}\Bigl(S>\frac{N}{D}\Bigr)\leqslant\exp\Bigl(-\frac{N^2}{2nD^2}\Bigr)\leqslant\exp\Bigl(-\frac{N}{2D^2}\Bigr)=e^{-3D/2}.
\]
Since $C<L/2$, we have $|\mathcal H_t|\leqslant1+LC\leqslant L^2=4^D<e^{3D/2}$. By the union bound, some choice satisfies the claimed inequality for every $H\in\mathcal H_t$.
\end{proof}

\begin{proof}[Proof of Theorem~\ref{thm:colours}]
By Lemma~\ref{lem:width}, $\tw(G_D)\leqslant3D^4$. Let $H$ be a history given by Lemma~\ref{lem:contains} for the path constructed above, where every merge is given by Lemma~\ref{lem:merge}. We claim that, for every integer $h\in\{0,\dots,D\}$ and every sample of a set $J$ of size $2^h$ that occurs during the construction,
\begin{equation}\label{eq:share}
 \text{the density of $H$ in the sample is at most }\frac{|H\cap J|}{|J|}+\frac{h}{2D}.
\end{equation}
We use induction on $h$. If $h=0$, then every entry of the sample is the unique element of $J$, and the density of $H$ equals $|H\cap J|$. Now let $h\geqslant1$. The sample is obtained by merging samples of two disjoint sets $J_1$ and $J_2$ of size $2^{h-1}$ with $J=J_1\cup J_2$, after some step $t$. All entries of these samples are at most $t$. So the density of $H$ in each of these samples equals the density of $H\cap\{1,\dots,t\}$, which belongs to $\mathcal H_t$ by Lemma~\ref{lem:early}. By Lemma~\ref{lem:merge} and induction, the density of $H$ in the new sample is at most
\[
 \frac12\left(\frac{|H\cap J_1|}{2^{h-1}}+\frac{|H\cap J_2|}{2^{h-1}}\right)+\frac{h-1}{2D}+\frac1{2D}
 =\frac{|H\cap J|}{|J|}+\frac{h}{2D}.
\]
This proves~\eqref{eq:share}.

After step $L=2^D$ and the subsequent merges, the list consists of one sample of $\{1,\dots,L\}$. By Lemma~\ref{lem:kept}, every entry $s$ of this sample satisfies $z_s\in A_{p_L}$. By the choice of $H$, every entry of this sample belongs to $H$. So the density of $H$ in this sample is 1. Now~\eqref{eq:share} with $h=D$ gives $1\leqslant|H|/L+\frac12$, and so $|H|\geqslant L/2$. By Lemma~\ref{lem:short}, $C\geqslant|H|\geqslant L/2$, which contradicts the assumption that $C<L/2$. 
\end{proof}

\section{Limits of the construction and an open problem}\label{sec:upper}

The best-known bounds on the maximum queue-number of treewidth-$k$ graphs  are 
\[
 2^{\Omega(k^{1/4})}\leqslant Q(k)\leqslant 2^k-1 .
\]
The following open problem arises: Is there a constant $c>1$ such that $Q(k)\geqslant c^k$ for every $k\geq 2$? 

The next two results together show our analysis of the queue-number and treewidth of $G_D$ is tight up to constant factors. So $G_D$ does not answer the above question. 

\begin{proposition}\label{prop:upper}
For every integer $D\geqslant1$, $\qn(G_D)\leqslant2^D$.
\end{proposition}

\begin{proof}
Fix a depth-first preorder of $T$. Order the left vertices $z_p$ by the position of $p$ in this preorder, and order the right vertices $y_p$ by the position of $p$ in this preorder. Place all left vertices before all right vertices. Assign each edge $(z_p,y_q)$ to the queue indexed by the depth of $p$. There are $L=2^D$ queues, since the nodes in $P$ have depth in $\{1,\dots,L\}$.

Let $(z_p,y_q)$ and $(z_{p'},y_{q'})$ be edges in the same queue with $p\neq p'$ and $q\neq q'$, where $z_p$ precedes $z_{p'}$. Then $q$ is below $p$, and $q'$ is below $p'$. Since $p$ and $p'$ have the same depth, neither is below the other. Hence all nodes below $p$ precede all nodes below $p'$ in the depth-first preorder. So $y_q$ precedes $y_{q'}$, and the two edges do not nest.
\end{proof}

\begin{proposition}\label{prop:width}
For every integer $D\geqslant19$,
\[
 \tw(G_D)\geqslant 3D^4-1 .
\]
In particular, $\tw(G_D)=\Theta(D^4)$.
\end{proposition}

\begin{proof}
Let $m=\min\{L,k_0\}-1$. Starting at the root, repeatedly move to a child whose kept set is the whole active set of its parent. Since $m\leqslant k_0-1$ and $m<L$, this gives a node $p$ of depth $m$ with $|A_p|=m$, and $p$ has $M$ children with kept set $A_p$. For each such child $q$, the right vertex $y_q$ is adjacent to every vertex in $A_p$. Hence $G_D$ contains the complete bipartite graph $K_{m,M}$, which has treewidth $m$ since $M\geqslant m$. Together with Lemma~\ref{lem:width}, this shows that $\tw(G_D)=\Theta(D^4)$.
\end{proof}

\section*{Provenance}

Pat Morin's unfinished draft~\cite{morin} is an important precursor of this work. It attacks the second question of Heath, Leighton and Rosenberg through bounded-stack graphs built from expanders and paths. It also contains a version of Lemma~\ref{lem:colouring} for matchings, an argument for transferring queue layouts from a subdivision back to the original graph (as in Lemma~\ref{lem:subdivision}), and the idea of attaching a binary tree to constrain the possible vertex orders. We thank Pat Morin for making his draft public.
The proof of Theorem~\ref{thm:main} was found by GPT-6.3~Astra. The original proof was complicated and used harmonic analysis. Following the direction of the authors,  GPT-6.3~Astra found our much simpler combinatorial proof of the stronger result, Theorem~\ref{thm:tw}. The paper was completely revised by the authors, with the assistance of Claude Opus 5.5. Claude Opus 5.6 produced a Lean proof based on the written paper, which is available at \url{https://github.com/marcosmartinsalvador/queue_paper}.

\end{document}